\pdfoutput=1
\documentclass{article}
\usepackage{graphicx} %

\newif\ifusebiblatex
\usebiblatextrue
\usepackage[margin=1in]{geometry}
 \usepackage{times}
 \usepackage{amsmath,amsfonts,amsthm,bm}

\usepackage{dsfont}
\usepackage{mathtools}
\ifdefined\ifusebiblatex
  \ifusebiblatex\else\usepackage[sort]{cite}\fi
\else
  \usepackage[sort]{cite}
\fi

\usepackage[colorlinks,urlcolor=blue,citecolor=blue,linkcolor=blue]{hyperref}
 \usepackage{color}

\usepackage[capitalise,nameinlink,noabbrev]{cleveref}

\usepackage{thmtools}
\usepackage{thm-restate}

\usepackage{algorithm}
\usepackage[noend]{algpseudocode}

\usepackage{graphicx}
\usepackage{subcaption}

\newtheorem{theorem}{Theorem}
\newtheorem{lemma}{Lemma}

\newtheorem{remark}{Remark}
\newtheorem{proposition}{Proposition}

\newtheorem{definition}{Definition}

\def\1{\bm{1}}

\def\eps{{\epsilon}}

\newcommand{\defi}{\coloneqq}

\newcommand{\abs}[1]{\lvert #1\rvert}

\newcommand*\circledaux[1]{\tikz[baseline=(char.base)]{\node[shape=circle,draw,inner sep=0.8pt] (char) {#1};}}
\NewDocumentCommand{\circled}{m o}{%
    \IfNoValueTF{#2}{\circledaux{#1}}{\stackrel{\circledaux{#1}}{#2}}%
}

\def\vzero{{\bm{0}}}

\def\vb{{\bm{b}}}

\def\ve{{\bm{e}}}

\def\vu{{\bm{u}}}

\def\vx{{\bm{x}}}

\def\vy{{\bm{y}}}
\def\vz{{\bm{z}}}

\def\vxh{\widehat{\bm{x}}}

\def\clip{\mathrm{Clip}}

\def\mA{{\bm{A}}}

\def\mF{{\bm{F}}}

\def\mT{{\bm{T}}}

\newcommand\norm[1]{\left\| #1 \right\|}

\def\cB{{\mathcal{B}}}
\def\cC{{\mathcal{C}}}

\def\cX{{\mathcal{X}}}

\def\cZ{{\mathcal{Z}}}

\def\sR{{\mathbb{R}}}

\newcommand{\dist}{\mathrm{dist}}

\DeclareMathOperator{\sign}{sign}

\usepackage{tikz}

\usepackage[natbib, backend=biber, maxcitenames=3, minalphanames=3, maxbibnames=99, style=alphabetic, hyperref, backref, useprefix=true, uniquename=false, doi=false,url=false,eprint=false]{biblatex} %

\usepackage{csquotes}               %
\appto{\bibsetup}{\setlength{\emergencystretch}{2em}}

\DeclareCiteCommand{\cite}
  {\usebibmacro{prenote}}
  {\usebibmacro{citeindex}%
   \printtext[bibhyperref]{\usebibmacro{cite}}}
  {\multicitedelim}
  {\usebibmacro{postnote}}

\DeclareCiteCommand*{\cite}
  {\usebibmacro{prenote}}
  {\usebibmacro{citeindex}%
   \printtext[bibhyperref]{\usebibmacro{citeyear}}}
  {\multicitedelim}
  {\usebibmacro{postnote}}

\DeclareCiteCommand{\parencite}[\mkbibparens]
  {\usebibmacro{prenote}}
  {\usebibmacro{citeindex}%
    \printtext[bibhyperref]{\usebibmacro{cite}}}
  {\multicitedelim}
  {\usebibmacro{postnote}}

\DeclareCiteCommand*{\parencite}[\mkbibparens]
  {\usebibmacro{prenote}}
  {\usebibmacro{citeindex}%
    \printtext[bibhyperref]{\usebibmacro{citeyear}}}
  {\multicitedelim}
  {\usebibmacro{postnote}}

\DeclareCiteCommand{\citeauthor}
  {\usebibmacro{prenote}}
  {\ifciteindex
     {\indexnames{labelname}}
     {}%
   \printtext[bibhyperref]{\printnames{labelname}}}
  {\multicitedelim}
  {\usebibmacro{postnote}}

\DeclareCiteCommand{\footcite}[\mkbibfootnote]
  {\usebibmacro{prenote}}
  {\usebibmacro{citeindex}%
  \printtext[bibhyperref]{ \usebibmacro{cite}}}
  {\multicitedelim}
  {\usebibmacro{postnote}}

\DeclareCiteCommand{\footcitetext}[\mkbibfootnotetext]
  {\usebibmacro{prenote}}
  {\usebibmacro{citeindex}%
   \printtext[bibhyperref]{\usebibmacro{cite}}}
  {\multicitedelim}
  {\usebibmacro{postnote}}

\DeclareCiteCommand{\textcite}
  {\boolfalse{cbx:parens}}
  {\usebibmacro{citeindex}%
   \printtext[bibhyperref]{\usebibmacro{textcite}}}
  {\ifbool{cbx:parens}
     {\bibcloseparen\global\boolfalse{cbx:parens}}
     {}%
   \multicitedelim}
  {\usebibmacro{textcite:postnote}}

\newbibmacro{string+doiurlisbn}[1]{%
  \iffieldundef{doi}{%
    \iffieldundef{url}{%
      \iffieldundef{isbn}{%
        \iffieldundef{issn}{%
          #1%
        }{%
          \href{http://books.google.com/books?vid=ISSN\thefield{issn}}{#1}%
        }%
      }{%
        \href{http://books.google.com/books?vid=ISBN\thefield{isbn}}{#1}%
      }%
    }{%
      \href{\thefield{url}}{#1}%
    }%
  }{%
    \href{https://doi.org/\thefield{doi}}{#1}%
  }%
}

\DeclareFieldFormat{title}{\usebibmacro{string+doiurlisbn}{\mkbibemph{#1}}}
\DeclareFieldFormat[article,incollection,inproceedings]{title}%
    {\usebibmacro{string+doiurlisbn}{#1}}

\newcommand{\FixedPointNotation}{}
\input{includes/definitions.tex}

\title{Oracle complexity lower bounds for approximating\\ fixed points of weakly contractive $\ellp$  maps}
\author{%
  Jelena Diakonikolas\\
    University of Wisconsin-Madison\\
    \texttt{jelena@cs.wisc.edu}
    \and
  Crist\'{o}bal Guzm\'{a}n\\%
    Pontificia Universidad Católica de Chile\\
    \texttt{crguzmanp@uc.cl}%
    \and
  David Martínez-Rubio\\
    IMDEA Software Institute\\
    \texttt{david.martinezrubio@imdea.org}
}
\date{}

\begin{document}
\maketitle

\begin{abstract}
    We prove oracle lower bounds for approximating fixed-point residuals of maps $\mT: [0,1]^{\d} \to [0, 1]^{\d}$ that are nonexpansive in any fixed $\ellp$ norm, namely, which satisfy $\norm{\mT(\vx) - \mT(\vy)}_{\p} \leq \norm{\vx - \vy}_{\p}$ for some $\p \in [1, \infty]$. Our lower bounds establish that, given $\epsilon > 0,$ any possibly randomized algorithm that with constant probability outputs $\vxh$ such that $\norm{\mT(\vxh) - \vxh}_{\p} \leq \epsilon$ must make $\Omega\big(\frac{\d\log(1/\epsilon)}{\log(\d)}\big)$ queries to $\mT$ in the worst case, provided $\d \ll \mathrm{poly}(1/\epsilon)$. The bounds extend to $(1-\gamma)$-contractions for $\gamma<\epsilon\d^{-1/\p}$ and are within a factor $O(\log \d)$ of known upper bounds for $\p\in\{2,\infty\}$. This answers Chen, Li, and Yannakakis' question on improving $\Omega(\log(1/\epsilon))$ lower bounds beyond $\elltwo$.
\end{abstract}

\section{Introduction}

Fixed-point equations with contractive and nonexpansive maps are pervasive across game theory, mathematical programming, machine learning, and the theory of computing \citep{facchinei2007finite,yannakakis2009equilibria,chen2025computing,todd2013computation,BauschkeCombettes2017,ParikhBoyd2014,Bellman1957,Puterman1994,BertsekasTsitsiklis1996,SuttonBarto2018}. In this work, our focus is on maps $\newtarget{not:operator}{\mT}: [0, 1]^{\newtarget{not:dimension}{\d}} \to [0, 1]^{\d}$ that are $(1-\gamma)$-contractive with respect to an $\newtarget{not:norm}{\ellp}$ norm, for $\newtarget{not:norm-exponent}{\p} \in [1, \infty]$; namely, for all \( \vx, \vy \in [0, 1]^{\d}\)
\(
    \norm{\mT(\vx) - \mT(\vy)}_{\p} \leq (1-\gamma)\norm{\vx - \vy}_{\p},%
\)
where $\newtarget{not:gap}{\gamma} \geq 0$ is either equal to zero or close to it, as specified below. Our goal is to determine the oracle complexity, defined by the number of evaluations of $\mT$ %
needed to construct $\newtarget{not:output}{\vxh} \in [0, 1]^{\d}$ such that $\norm{\mT(\vxh) - \vxh}_{\p} \leq \epsilon$, where $\newtarget{not:accuracy}{\epsilon} > 0$ is  given, particularly in the regime where both $\epsilon$ and $\gamma$ are bounded by a high-order polynomial in $1/\d$.
In the considered setting, the existence of fixed points $\vx_* = \mT(\vx_*)$ is guaranteed by the classical Banach's fixed-point theorem for $\gamma \in (0, 1)$ \citep{banach1922operations}, and by Brouwer's fixed-point theorem for $\gamma = 0$ \citep{brouwer1911abbildung}. However, the oracle complexity of finding points $\vxh \in [0, 1]^{\d}$ with an $\epsilon$ fixed-point residual, $\norm{\mT(\vxh) - \vxh}_{\p} \leq \epsilon$ of self-maps of $[0, 1]^{\d}$ satisfying the $(1-\gamma)$-contractivity is not well understood, particularly in the considered regime where $\epsilon$ and $\gamma$ are small as a function of the dimension. %
As noted by Chen, Li, and Yannakakis~\citep{chen2025computing} for the case $\p = \infty,$ such problems are central to determining polynomial-time solvability of fundamental problems in game theory such as simple stochastic games and their extensions. While this question is well-understood in the Euclidean case ($\p = 2$) \citep{sikorski2009computational} and much progress has been made from the aspect of upper bounds for $\p \neq 2$ over the last two years  \citep{chen2025computing,haslebacher2026query,chen2026quadratic,daskalakis2026polynomial,soleymani2026quasipolynomial,hexagon:2612.00833v2}, prior to this work, very little was known from the aspect of lower bounds. In particular, Chen, Li, and Yannakakis~\citep{chen2025computing} noted that for the $\p = \infty$ case, no oracle lower bound better than $\Omega(\log(1/\epsilon))$ was known. Our recent work \citep{diakonikolas2026stochastic} provided a lower bound $\Omega(1/\epsilon)$ for $\ellinf$ nonexpansive maps in the high-dimension/low-accuracy regime $\d = \Omega(1/\epsilon)$. This lower bound is no better than $\Omega(\d)$ when $\d \ll \mathrm{poly}(1/\epsilon),$ which is the setting considered here. In this work, we provide near-tight lower bounds of the order $\Omega\big(\frac{\d \log(1/\epsilon)}{\log(\d)}\big)$ for $\d \ll \mathrm{poly}(1/\epsilon)$\footnote{We use $\d \ll \mathrm{poly}(1/\epsilon)$ to indicate that $\d$ is bounded by some sufficiently small-order polynomial in $1/\epsilon$.} and $\gamma < \epsilon/\d^{1/\p}$ for all $\p \in [1, \infty],$ matching the upper bounds for the cases $\p = \infty$ \citep{chen2025computing} and $\p = 2$ \citep{huang1999approximating}, up to a $O(\log(\d))$ factor.

\begin{definition}[Problem class $\cB_{\p, \epsilon}$]\label{def:problem-class}
    Let $\p \in [1, \infty]$ and $\epsilon > 0$. We define the problem class $\newtarget{not:problem-class}{\cB_{\p, \epsilon}}$ as the class of all problem instances of the following form: given oracle access to an operator $\mT: [0, 1]^{\d} \to [0, 1]^{\d}$ that is nonexpansive on $[0, 1]^{\d}$ with respect to the $\ellp$ norm, the goal is to output $\vxh \in [0, 1]^{\d}$ with fixed-point residual $\norm{\mT(\vxh) - \vxh}_{\p} \leq \epsilon,$ with probability at least $2/3.$
\end{definition}

An algorithm accesses $\mT$ by querying $\vx\in[0,1]^{\d}$ and receiving $\mT(\vx)$. Its next query may depend on the previous query-answer pairs and its internal randomness. We lower bound the worst-case query budget $\newtarget{not:query-budget}{\Nqueries}$ for \Cref{def:problem-class}.

The bound is within a factor $O(\log\d)$ of the best upper bounds for $\elltwo$ and $\ellinf$ \citep{chen2025computing,huang1999approximating}. See \Cref{thm:ell-infty-lower-bound,thm:ell-p-lower-bound} for the precise statements.

\begin{theorem}[Main Theorem; Informal]\label{thm:main}
    Fix $\p \in [1, \infty]$ and $0 < \epsilon = O(\d^{-(2 - 1/\p + a)}),$ for a constant $a > 0$. Any algorithm that solves all instances in  $\cB_{\p, \epsilon}$ must make $\Omega\big(\frac{\d\log(1/\epsilon)}{\log(\d)}\big)$ oracle queries in the worst case. %
\end{theorem}

\begin{remark}[Fixed-point residual vs distance to fixed points]
    A lower bound for the fixed-point residual also implies a lower bound for approximation in distance to a fixed point.
Indeed, if $\vz$ is a fixed point of $\mT$, then $\norm{\mT(\vxh) - \vxh}_{\p} \leq \norm{\vxh - \vz}_{\p} + \norm{\mT(\vxh) - \mT(\vz)}_{\p} \leq 2\norm{\vxh - \vz}_{\p},$ where we used the triangle inequality, $\vz = \mT(\vz)$, and nonexpansivity of $\mT.$ But, more importantly, it is already known that, for $\ellinf$-nonexpansive operators, no algorithm, whether deterministic or randomized, can output $\vxh$ such that $\norm{\vxh - \vz}_{\p} \leq \epsilon$ for $\epsilon$ smaller than an absolute constant (in particular, for $\epsilon \leq 1/8$) with a uniformly bounded expected number of oracle queries, already in dimension $\d = 2$ (see  \cite[Theorem~2]{chen2025computing}). Thus, upper and lower bounds for the fixed-point residual are more informative in this problem setting.
\end{remark}

\begin{remark}[Lower bounds for contractive maps]
Recent work has sought query bounds polylogarithmic in $1/\gamma$ for $(1-\gamma)$-contractions. To transfer our lower bound, take $\epsilon\in(0,1)$, $0<\gamma<\epsilon/\d^{1/\p}$, and a nonexpansive self-map $\mT$ of $[0,1]^d$. The map $\newtarget{not:damped-map}{\mTgamma}=(1-\gamma)\mT$ is a $(1-\gamma)$-contractive cube map, and each query to it uses one query to $\mT$. Since $\norm{\mT(\vx)}_{\p}\leq\d^{1/\p}$, the triangle inequality gives $\norm{\mT(\vx)-\vx}_{\p}\leq\norm{\mTgamma(\vx)-\vx}_{\p}+\gamma\d^{1/\p}$. Thus an $\eps_0$-residual point for $\mTgamma$ is an $(\eps_0+\gamma\d^{1/\p})$-residual point for $\mT$, with the same query budget and success probability. Taking $\eps_0=\epsilon/2$ and $\gamma\leq\epsilon/(2\d^{1/\p})$ gives the worst-case bound $\Omega\big(\frac{\d\log(1/\epsilon)}{\log \d}\big)$ for $\epsilon/2$ residual and success probability $2/3$ when $\d\ll\mathrm{poly}(1/\epsilon)$.
\end{remark}

\begin{remark}[Parameter regime]
    Our lower bounds require that $\epsilon$ is smaller than a sufficiently large polynomial in the inverse dimension (roughly between $1/\d$ and $1/\d^2$). We note here that it is necessary for $\epsilon$ to be bounded by $1/\d$ to obtain a lower bound of the same order as stated in \Cref{thm:main} at least for $\p = \infty$, because classical Halpern iteration gives an oracle \emph{upper} bound for the same problem of the order $O(1/\epsilon).$
\end{remark}

We review the complexity of approximating fixed points in Lipschitz regimes.

\emph{Complexity of Brouwer fixed points.} A general class of problems with operators that are $L$-Lipschitz continuous for some $L > 0$, namely, that satisfy $\norm{\mT(\vx) - \mT(\vy)} \leq L \norm{\vx - \vy}$ for all pairs $\vx, \vy$ on a compact convex domain $\newtarget{not:domain}{\cX} \subset \sR^{\d}$ that $\mT$ self-maps, and where the goal is at most $\epsilon > 0$ fixed-point residual, has been studied under the name ``Brouwer fixed points'' within theory of computing, most commonly for $\norm{\cdot} = \norm{\cdot}_\infty$ and $\cX = [0, 1]^{\d}$. When $L > 1$ and  bounded away from one, that is, when the operator is \emph{expansive}, the complexity is well-known to be exponential in the dimension \citep{hirsch1989exponential,chen2008matching}. This exponential complexity persists even in Euclidean ($\elltwo$) settings \citep{attias2025fixed}.

\emph{Oracle complexity in high-dimension/low-accuracy regimes.} For $(1-\gamma)$-contractive operators ($\gamma \in (0, 1)$), classical Banach-Picard iteration initialized at $\vx_0$ has oracle complexity $O\big(\frac{\log(\dist(\vx_0, \vx_*)/\epsilon)}{-\log(1-\gamma)}\big)$ on any metric space with metric $\dist$ with respect to which $\mT$ is contractive. This bound is $O\big(\frac{\log(1/\epsilon)}{\gamma}\big)$ when $\gamma$ is close to zero. It is known to be tight when the metric is the  $\elltwo$ norm \citep{ParkRyu:2022,traub1984optimal,chou1987optimality,sikorski1987complexity,nemirovsky1991optimality}.
For nonexpansive operators  ($\gamma = 0$) $\mT$ that are defined on a convex domain and have a fixed point $\vx_* = \mT(\vx_*)$, classical Halpern iteration \citep{halpern1967fixed} initialized at some $\vx_0$ provides an upper bound $O\big(\frac{\|\vx_0 - \vx_*\|}{\epsilon}\big)$, where $\norm{\cdot}$ is the norm with respect to which $\mT$ is nonexpansive. The upper bound holds with respect to an arbitrary such norm, including the $\elltwo$ norm \citep{lieder2021convergence} and more general norms  \citep{Sabach:2017,contreras2023optimal}. On the lower bound side, a sequence of papers \citep{diakonikolas2020halpern,diakonikolas2021potential,ParkRyu:2022} led to matching lower bounds when the distance metric is the $\elltwo$ norm. No lower bounds were known for other norms, until Diakonikolas, Guzm\'an, and Mart\'inez-Rubio~\citep{diakonikolas2026stochastic} proved a matching lower bound for the $\ellinf$ norm.
Beyond the contractive and nonexpansive regimes, Diakonikolas~\citep{diakonikolas2026pushing} provided upper bounds for self-maps of bounded convex sets with small, controlled expansion under an arbitrary convex metric, interpolating between the tractable regimes with contractive and nonexpansive operators and intractable regimes with general Lipschitz operators described above.

\emph{Oracle complexity and runtime at high accuracy.} Most work in this regime considers operators that are nonexpansive (or contractive with small $\gamma > 0$) with respect to the $\ellp$ norm, with $\cX = [0, 1]^{\d}$ as the canonical example set. The upper bound $\d \log(1/\epsilon)$ has been known for the $\p = 2$ case since the 1990s \citep{huang1999approximating,sikorski1993ellipsoid}, while Sikorski~\citep{sikorski2009computational} attributes a matching lower bound to private communication with Khachiyan. Outside of the $\p = 2$ case, no oracle upper bounds subexponential in both $\d$ and $\log(1/\epsilon)$ were known until 2024, when an $O(\d^2 \log(1/\epsilon))$ upper bound for the $\p = \infty$ case was obtained by Chen, Li, and Yannakakis~\citep{chen2025computing} in their conference paper and subsequently improved to $O(\d \log(1/\epsilon))$ in their journal version. The same earlier $O(\d^2\log(1/\epsilon))$ oracle upper bound was then provided by Haslebacher et al.~\citep{haslebacher2026query} for all other values of $\p.$ Both these results provide algorithms that run in exponential time in the dimension. This prompted a series of follow-up work, improving the runtime first to quasi-polynomial in the $\p = 1$ \citep{chen2026quadratic} and $\p = \infty$ \citep{chen2026quadratic,soleymani2026quasipolynomial}
settings, then polynomial for even, constant integers $\p$ \citep{daskalakis2026polynomial}, and finally to polynomial bit complexity outside the evaluation oracle for $\ellinf$ contractions \citep{OAI:Strongly-polynomial-linear-programming-November-24-2026}. Hajiaghayi and Mittal~\citep{hexagon:2612.00833v2} give explicit polynomial bounds in the dimension, $\log(1/\gamma)$, and the logarithm of the inverse distance tolerance. Chen, Li, and Yannakakis~\citep{chen2025computing} asked whether the known $\Omega(\log(1/\epsilon))$ lower bound for $\p\ne2$ could be improved.

\textbf{Notation.} We use lowercase bold letters for vectors, and uppercase bold letters for matrices and operators. For a vector $\vx,$ $[\vx]_i$ (or simply $x_i$ if indexing is unambiguous) denotes its $i^{\rm th}$ coordinate.  We define $[m] := \{1, \dots, m\}$. We use $\newtarget{not:sign}{\sign}$ to denote the sign function: $\sign(t) = 1$ if $t \geq 0$ and otherwise $\sign(t) = -1.$ Notation $(\cdot)_+$ is defined via $(x)_+ = \max\{0, x\}$, while, given $\lambda \geq 0$,  $\newtarget{not:clip}{\clip_{\lambda}}(x) = \min\{\lambda, \max\{x, -\lambda\}\}$, which is also the orthogonal projection of $x$ onto the interval $[-\lambda, \lambda]$. The clipping operation $\clip_\lambda(\vx)$ for a vector $\vx \in \sR^{\d}$ is defined coordinate-wise as $[\clip_\lambda(\vx)]_i = \clip_\lambda(x_i),$ $i \in [\d].$ We use $\newtarget{not:basis}{\ve_{i}}$ to denote the $i^{\rm th}$ standard basis vector in $\sR^{\d}.$ Absolute values, signs, and positive parts of vectors are taken coordinate-wise and $\mathbf{1}$ is the all-ones vector.

\section{Our Lower Bounds}
\label{sec:general-lb}

We begin with a general construction that we will separately apply for our problems of interest. The general construction is a family of operators indexed by an unknown parameter $\newtarget{not:hidden-target}{\vz}\in[0,1]^{\d}$ and a (to be defined) clipping function $\newtarget{not:threshold}{\lambdaz}=\lambdaz_{\vz}:[0,1]^{\d}\to[0,1]$ that may depend on $\vz$,
\begin{equation}
    [\newtarget{not:hard-map}{\mTz}(\vx)]_i := \z_{i} + \clip_{\lambdaz(\vx)}(x_i - \z_{i}), \quad i \in [\d],  \label{eq:ell_infty-op-family}
\end{equation}
The residual formulas below follow from the coordinatewise clipping in \eqref{eq:ell_infty-op-family}.
\begin{lemma}\label{lemma:basic-op-family-properties}
    The operator $\mTz$ defined by \eqref{eq:ell_infty-op-family} self-maps $[0,1]^{\d}$ and satisfies
    \begin{align}
        [\mTz(\vx)]_i- x_i &=\sign(\z_{i}-x_i) (|x_i-\z_{i}|-\lambdaz(\vx))_+ \label{eq:op_residual}\\
        \|\mTz(\vx)-\vx\|_{\infty} &= (\|\vx-\vz\|_{\infty}-\lambdaz(\vx))_+ \label{eq:infty_norm_residual}\\
        \|\mTz(\vx)-\vx\|_1 &= \sum_{i}(|x_i-\z_{i}|-\lambdaz(\vx))_+. \label{eq:1_norm_residual}
    \end{align}
\end{lemma}
\begin{proof}
   By the definition of clipping, $[\mTz(\vx)]_i$ lies between $x_i$ and $\z_{i}$ for every $i\in[\d]$, proving the self-mapping property.
   Let $i\in[\d]$, and suppose first that $|x_i-\z_{i}|\leq \lambdaz(\vx)$ (i.e., the clipping operator is inactive).
By \eqref{eq:ell_infty-op-family}, the residual coordinate is $[\mTz(\vx)]_i-x_i=(\z_i-x_i)+(x_i-\z_i)=0$, which also equals the right-hand side of \eqref{eq:op_residual}. If $|x_i-\z_i|>\lambdaz(\vx)$, the residual coordinate is $(\z_i-x_i)-\sign(\z_i-x_i)\lambdaz(\vx)=\sign(\z_i-x_i)(|x_i-\z_i|-\lambdaz(\vx))_+$.
   This proves \eqref{eq:op_residual}, while  \eqref{eq:infty_norm_residual} and  \eqref{eq:1_norm_residual} follow as an immediate consequence.
\end{proof}

We distinguish queries that reveal $\vz$ from those that give limited information. We compare the residual to a threshold $\hstep$ proportional to the target accuracy, using the $\ell_1$ norm for finite $\p$ and the $\ellinf$ norm for $\p=\infty$.

\begin{definition} \label{def:saturated-revealing-queries}
Let $\newtarget{not:saturation}{\hstep}>0$, $s\in\{1,\infty\}$, and let $\mT$ be given by \eqref{eq:ell_infty-op-family}. We say that a query is {\em saturated} if $\|\mT(\vx) - \vx\|_s=\hstep$, and {\em revealing} if $\|\mT(\vx) - \vx\|_s<\hstep$.
\end{definition}

We place the fixed point on a grid $\G^{\d}$ of $n^{\d}$ parameters so that each output $\vxh$ is an $\epsilon$-residual point for at most one parameter. For uniform $\vz$, a deterministic algorithm's success probability is at most its number of possible outputs divided by $n^{\d}$.

For the $\lambdaz(\cdot)$ functions that we will specify, one should think of each operator evaluation as taking a step toward the target fixed point $\vz$. A revealing step determines the fixed point in $\G^{\d}$. A saturated step, comparing two coordinates that move in the same or opposite directions, reveals the difference or sum of the corresponding coordinates of $\vz$. We show that, given a query history, a small number of these relations together with the index and direction of the largest coordinate move determine the saturated step, which limits how many distinct outputs the algorithm can produce.

\begin{proposition} \label{lem:counting-lemma}
Let $\d,n\geq 1$ be integers, $s\in\{1,\infty\}$, and $\newtarget{not:spacing}{\Delta}>2\hstep>0$. Set $\newtarget{not:grid}{\G}=\{0,\Delta,\ldots,(n-1)\Delta\}\subseteq [0,1]$.
For each $\vz\in \G^{\d}$, let $\lambdaz=\lambdaz_{\vz}$ be a nonnegative clipping function, and consider the class of operators \eqref{eq:ell_infty-op-family} with $\vz\in \G^{\d}$. Suppose the following properties hold:
\begin{enumerate}
    \item[(i)] For all $\vx\in[0,1]^{\d}$ and $\vz\in \G^{\d}$, $\|\mTz(\vx)-\vx\|_s\leq \hstep$.
    \item[(ii)] For each fixed query $\vx$, a revealing oracle answer $\vy$ (i.e., $\|\vy-\vx\|_s<\hstep$) uniquely determines $\vz \in \G^{\d}$. %
    \item[(iii)]
For each fixed query $\vx$, the parameters that give revealing answers lie in $S_1(\vx)\times\cdots\times S_{\d}(\vx)$ for some $S_i(\vx)\subseteq\G$ with $|S_i(\vx)|\leq2$.
\end{enumerate}
Then any deterministic algorithm over the class of instances indexed by $\G^{\d}$ that interacts with an evaluation oracle making at most $\Nqueries$ queries has at most $K(\Nqueries,\d)\leq (4\d)^{\Nqueries+\d}$ different outputs.
\end{proposition}
\begin{proof}
Fix a deterministic algorithm that makes at most $\Nqueries$ queries. Form the tree of possible query-answer histories $(\vx_t,\vy_t)_{t\geq 0}$ over parameters $\vz\in\G^{\d}$. A history determines the next query or, if the algorithm stops, its output. Thus the number of leaves bounds the number of outputs.

Given a history $(\vx_\tau,\vy_\tau)_{0\leq\tau<t}$, let $\newtarget{not:consistent-targets}{\cZ_{t-1}}\subseteq\G^{\d}$ be its consistent parameters. We maintain $\cZ_{t-1}\subseteq\{\vu\in\G^{\d}:\newtarget{not:history-system}{\mA_{t-1}\vu=\vb_{t-1}}\}$, with independent rows in $\mA_{t-1}$. Initially, the history, $\mA_{-1}$, and $\vb_{-1}$ are empty.

Suppose the algorithm queries \(\vx_t\) and receives \(\vy_t\). By $(i)$, the response is either revealing or saturated. If it is revealing, then by $(ii)$, it determines \(\vz\) uniquely. The subtree following this response has only one leaf, so we may prune it at this response without changing the number of leaves.

    Consider now the saturated case \(\norm{\vy_t-\vx_t}_s=\hstep\). Let \(\newtarget{not:clipped-coordinates}{\cC_{t}}=\{i\in[\d]:y_{t,i}\ne x_{t,i}\}\) be the set of clipped coordinates, which is nonempty since $\hstep>0$, and let $\newtarget{not:anchor}{\istar} := \min\{i \in \cC_t: |y_{t,i} - x_{t,i}| = \norm{\vy_t - \vx_t}_\infty\}$ which is then well defined. For \(i\in\cC_t\), let \(\newtarget{not:movement-sign}{\sigmamove{t,i}}=\sign(y_{t,i}-x_{t,i})=\sign(\z_{i}-x_{t,i})\) by \eqref{eq:op_residual}. Since there is clipping, \eqref{eq:op_residual} gives, after multiplying by $\sigmamove{t,i}$ and reorganizing,
\begin{equation}\label{eq:clipped-coordinate-identity}
    \sigmamove{t,i}(\z_{i}-x_{t,i})
    =|y_{t,i}-x_{t,i}|+\lambdaz_{\vz}(\vx_t).
\end{equation}
Subtracting this identity for \(i \in \cC_t\) from the one for \(\istar\) cancels $\lambdaz(\vx)$ and gives
\begin{equation}\label{eq:fixed-op-equation}
    \sigmamove{t,\istar}(\z_{\istar}-x_{t,\istar})
    -\sigmamove{t,i}(\z_{i}-x_{t,i})
    =\norm{\vy_t-\vx_t}_\infty-|y_{t,i}-x_{t,i}|.
\end{equation}
We go through \(i\in\cC_t\setminus\{\istar\}\) in order and add the equation \eqref{eq:fixed-op-equation} whenever its coefficient row (treating $\vz$ as the vector of variables) increases the rank of the system. This leads to \(\mA_t\vz=\vb_t\), an enlarged system satisfied by every parameter vector \( \vz \in \cZ_t\). If \(|\cC_t|=1\), no equations are added.

Observe that the right-hand side of \eqref{eq:fixed-op-equation} must be in $[0, \hstep).$ On the other hand, because $\vz \in \G^{\d},$ $\sigmamove{t, \istar}\z_{\istar} - \sigmamove{t, i}\z_{i}$ is an integer multiple of $\Delta > 2\hstep.$ Thus, for a fixed query $\vx_t$ and fixed pairs $(\istar,\sigmamove{t,\istar})$ and $(i,\sigmamove{t,i})$, this multiple lies in the interval $\sigmamove{t,\istar}x_{t,\istar}-\sigmamove{t,i}x_{t,i}+[0,\hstep)$, which contains at most one multiple of $\Delta$. Thus, at a fixed history, all possible oracle answers that give the same coordinate-sign pair $(\istar,\sigmamove{t,\istar})$ and the same coordinate-sign pairs of the added equations produce the same enlarged linear system.

    We now argue that each choice of added linear equations along with the choice of $(\istar, \sigmamove{t, \istar})$ determines the oracle answer.
    Fix $(\istar, \sigmamove{t, \istar})$ and let $\newtarget{not:candidate-pairs}{\It} = \emptyset.$
For each \(i\ne \istar\), consider both possible values of \(\sigmamove{t,i}\) in the left-hand side of \eqref{eq:fixed-op-equation}. If, given $\sigmamove{t, i},$ the coefficient row of \eqref{eq:fixed-op-equation} lies outside the row span of \(\mA_t\), then \(i\) cannot be clipped with that sign, since every clipped row is in this span. Otherwise, add $(i,\sigmamove{t,i})$ to $\It$, and note that  \(\mA_t\vz=\vb_t\) determines the value of $\sigmamove{t, i_{*}}\z_{\istar} - \sigmamove{t, i}\z_{i}$. In particular, fixing $\sigmamove{t, i},$ we have
\begin{equation}\label{eq:recover-clipped-magnitude}
    \begin{aligned}
   \big(\sigmamove{t, i}(y_{t, i} - x_{t, i})\big)_+ &=  \bigl(\norm{\vy_t-\vx_t}_\infty
       -\sigmamove{t,\istar}(\z_{\istar}-x_{t,\istar})
       +\sigmamove{t,i}(\z_{i}-x_{t,i})\bigr)_+
       \\
    &=\bigl(\sigmamove{t,i}(\z_{i}-x_{t,i})-\lambdaz_{\vz}(\vx_t)\bigr)_+,
\end{aligned}
\end{equation}
where the second equality uses the identity \eqref{eq:clipped-coordinate-identity} for \(\istar\).
Notice that the last expression is positive exactly when \(i\) is clipped with the tested sign $\sigmamove{t, i}$. Observe further that, for the tested sign $\sigmamove{t, i},$ the value of $-\sigmamove{t,\istar}(\z_{\istar}-x_{t,\istar}) +\sigmamove{t,i}(\z_{i}-x_{t,i})$ is fully determined by the linear system and the query $\vx_t$. Thus when $i$ is clipped for the fixed $\sigmamove{t, i},$ the value of $y_{t, i}$ can be recovered from \eqref{eq:recover-clipped-magnitude}, provided $\norm{\vy_t-\vx_t}_\infty$ is recovered too.
    It remains to determine \(\norm{\vy_t-\vx_t}_\infty\). For \(s=\infty\), this quantity equals \(\hstep\). For \(s=1\):
\begin{align*}
    \hstep &= \|\mTz(\vx)-\vx\|_1 \circled{1}[=] \norm{\vy_t - \vx_t}_\infty
        + \sum_{i\in\cC_t \setminus \{\istar\}}(|x_i-\z_{i}|-\lambdaz(\vx))_+ \\
    &\circled{2}[=] \norm{\vy_t - \vx_t}_\infty
        + \sum_{(i, \sigmamove{t, i}) \in \It}
        \bigl(\norm{\vy_t - \vx_t}_\infty -\sigmamove{t,\istar}(\z_{\istar}-x_{t,\istar}) +\sigmamove{t,i}(\z_{i}-x_{t,i})\bigr)_+
\end{align*}
    where $\circled{1}$ separates the contribution of $\istar$ from the other nonzero terms in \eqref{eq:1_norm_residual}. For $\circled{2}$, we used \eqref{eq:recover-clipped-magnitude} and that every $i\in\cC_t\setminus\{\istar\}$ contributes its observed coordinate-sign pair $(i,\sigmamove{t,i})$ to $\It$, because its row lies in the span of $\mA_t$.
The last identity is a fully specified scalar equation for $\norm{\vy_t - \vx_t}_\infty$ with a unique solution, since the right-hand side is strictly increasing in $\norm{\vy_t - \vx_t}_\infty$.
This value now fully determines all $y_{t, i}$ for clipped coordinates $i$ by \eqref{eq:recover-clipped-magnitude}. Unclipped coordinates satisfy $y_{t,i}=x_{t,i}$ by \eqref{eq:op_residual}.

We now bound the number of leaves below a history with \(\operatorname{rank}(\mA_{t-1})=\rho\) and at most \(q\) remaining queries by \((4\d)^{q+\d-\rho}\) by induction on $q$. The bound holds trivially when \(q=0\), since in that case, the current query node is the only leaf. Otherwise, the system \(\mA_{t-1}\vz=\vb_{t-1}\) determines \(\vz\) up to its \(\d-\rho\) free coordinates. By $(iii)$, among parameter vectors $\vz$ that give a revealing oracle answer to \(\vx_t\), each free coordinate takes at most two values. Thus revealing oracle answers contribute at most \(2^{\d-\rho}\) leaves in total. For a saturated oracle answer with rank increase \(k\), the induction hypothesis gives at most \((4\d)^{q-1+\d-\rho-k}\) leaves.
In that case, there are at most \((2\d)^{k+1}\) such oracle answers, at most one per choice of the anchor pair $(i_*, \sigma_{t, i_*})$ and the \(k\) added pairs $(i, \sigma_{t, i})$. Our upper bound comes from overcounting the possible choices for each coordinate $i \in [\d]$ ($k$ of them), $\istar \in [\d]$, and the two possible signs for each. Summing over the possible oracle answers gives
$2^{\d-\rho}+\sum_{k=0}^{\d-\rho}(2\d)^{k+1}(4\d)^{q-1+\d-\rho-k}=2^{\d-\rho}+(4\d)^{q+\d-\rho}(1-2^{-(\d-\rho+1)})\leq(4\d)^{q+\d-\rho}$.
At the root, \(q=\Nqueries\) and \(\rho=0\).
\end{proof}

%
%

Our family of operators for the $\ellinf$ case is the one defined in \eqref{eq:ell_infty-op-family}, where the clipping function is defined as
\begin{equation}
    \lambdaz(\vx) := \max\Big\{\norm{\vx - \vz}_\infty - \hstep, \frac{\norm{\vx - \vz}_\infty}{2}\Big\}. \label{eq:ell_infty-clip-param}
\end{equation}
We first verify that this operator family can be used to define instances in $\cB_{\infty, \epsilon}.$ By \Cref{lemma:basic-op-family-properties}, the operator family defined in \eqref{eq:ell_infty-op-family} self-maps $[0,1]^{\d}$ irrespective of the clipping function $\lambdaz(\vx),$ so we only need to argue nonexpansivity.

\begin{lemma}\label{lemma:ell_infty-T-in-class}
    Fix any $\vz \in [0, 1]^{\d}$ and $\hstep > 0.$ Then, $\mT^\vz$ defined by \eqref{eq:ell_infty-op-family} with clipping function \eqref{eq:ell_infty-clip-param} is nonexpansive with respect to the $\ellinf$ norm.
\end{lemma}

\begin{proof}
The maximum and minimum of two $1$-Lipschitz real-valued functions are $1$-Lipschitz. Thus $\lambdaz$ is $1$-Lipschitz in $\ellinf$ by \eqref{eq:ell_infty-clip-param}, and so is each coordinate $[\mTz(\vx)]_i=\z_i+\min\{\lambdaz(\vx),\max\{-\lambdaz(\vx),x_i-\z_i\}\}$. Taking the maximum over coordinates gives nonexpansivity in $\ellinf$.
\end{proof}

The residual formula below identifies when an $\ellinf$ query is revealing.

\begin{lemma}\label{lemma:ell_infty-op-properties}
    Fix any $\vz \in [0, 1]^{\d}$ and $\hstep > 0.$ Then $\vz$ is the unique fixed point of $\mT^\vz$.
For every $\vx\in[0,1]^{\d}$, $\norm{\mT^\vz(\vx)-\vx}_\infty=\min\{\hstep,\norm{\vx-\vz}_\infty/2\}$.

\end{lemma}

\begin{proof}
By \eqref{eq:ell_infty-clip-param}, the difference $\norm{\vx-\vz}_\infty-\lambdaz(\vx)$ equals $\min\{\hstep,\norm{\vx-\vz}_\infty/2\}$. This is nonnegative, so \eqref{eq:infty_norm_residual} gives the same value for the residual. Since $\hstep>0$, it vanishes exactly at $\vx=\vz$.
\end{proof}

\begin{theorem}[Lower bound for $\ellinf$-nonexpansive maps on the unit cube]
\label{thm:ell-infty-lower-bound}
Let $\epsilon\in(0,1/10]$ and $n=\lfloor 1/(5\epsilon)\rfloor+1$. Any randomized algorithm that solves all instances in $\cB_{\infty,\epsilon}$ using at most $\Nqueries$ queries per instance
must satisfy $\Nqueries\geq\frac{\d\log(n)-\log(3/2)}{\log(4\d)}-\d$.
In particular, for any fixed $a>0$, if $\epsilon=O(\d^{-(1+a)})$, then
\(
    \Nqueries=\Omega\big(\frac{\d\log(1/\epsilon)}{\log \d}\big).
\)
\end{theorem}

\begin{proof}
Let $\hstep=2\epsilon$ and $\Delta=5\epsilon$.
We consider the family of instances given by \eqref{eq:ell_infty-op-family} with clipping function \eqref{eq:ell_infty-clip-param} and grid parameters $\vz\in \G^{\d}$ as in \Cref{lem:counting-lemma}.
\Cref{lemma:ell_infty-T-in-class,lemma:ell_infty-op-properties} establish nonexpansivity and uniqueness of the fixed point. We check the hypotheses of \Cref{lem:counting-lemma} for $s=\infty$.
\textup{(i)}~This follows directly from \Cref{lemma:ell_infty-op-properties}.
\textup{(ii)}~Let $\vx\in[0,1]^{\d}$ be a revealing query and $\vy$ be the corresponding answer. By \Cref{lemma:ell_infty-op-properties} and \eqref{eq:ell_infty-clip-param}, $\lambdaz(\vx)=\frac12\norm{\vx-\vz}_\infty=\norm{\vy-\vx}_\infty<\hstep$. If $i$ is a clipped coordinate (i.e., $y_i\neq x_i$), then $\z_{i}=y_i-\lambdaz(\vx)\sign(x_i-y_i)$, hence $\z_{i}$ is uniquely determined by the query-answer pair. If $i$ is not clipped, then $|x_i-\z_{i}|\leq \lambdaz(\vx)<\hstep<\Delta/2$; this determines $\z_{i}\in \G$ uniquely as well.
\textup{(iii)}~For $i\in[\d]$, let $S_i(\vx)=\G\cap(x_i-2\hstep,x_i+2\hstep)$.
Each parameter $\vz$ giving a revealing answer belongs to $\prod_{i=1}^{\d} S_i(\vx)$, since $\norm{\vx-\vz}_\infty<2\hstep$. Each $S_i(\vx)$ has at most two elements, since $2\Delta>4\hstep$.

By \Cref{lemma:ell_infty-op-properties}, since $\epsilon<\hstep$, an output $\vxh$ satisfies $\norm{\mTz(\vxh)-\vxh}_\infty\leq\epsilon$ if and only if $\norm{\vxh-\vz}_\infty\leq2\epsilon$. Distinct grid parameters are at distance at least $\Delta>4\epsilon$, so any fixed output is successful for at most one instance.
Now fix the internal randomness of the algorithm. By \Cref{lem:counting-lemma}, the number of different outputs of the algorithm is bounded by $(4\d)^{\d+\Nqueries}$. On the other hand, the number of instances is $|\G|^{\d}=n^{\d}$, so its success probability over a uniformly chosen instance is at most $(4\d)^{\d+\Nqueries}/n^{\d}$.
The same bound holds after averaging over the algorithm's randomness. Success on every instance with probability at least $2/3$ then implies $(4\d)^{\d+\Nqueries}\geq\tfrac23 n^{\d}$, which gives the stated query bound.
The asymptotic claim follows from $n\geq1/(5\epsilon)$, since $\log(1/\epsilon)-\log(20\d)=\Omega(\log(1/\epsilon))$ in the specified regime.
\end{proof}

We now study the complexity of nonexpansive fixed-point equations for $\ellp$-norms with $1\leq \p<\infty$. The operators used for the $\ellinf$-case need not be nonexpansive for $\p<\infty$, thus we propose to work with the same operator class \eqref{eq:ell_infty-op-family} with a clipping function based on a ``water-filling'' operation:
\begin{equation}\label{eq:water-filling-threshold}
    \lambdaz(\vx)=0 \text{ if } \norm{\vx-\vz}_1\leq \hstep,\quad
    \sum_{i=1}^{\d}(|x_i-\z_i|-\lambdaz(\vx))_+=\hstep \text{ otherwise}.
\end{equation}
When $\norm{\vx-\vz}_1>\hstep$, the sum in \eqref{eq:water-filling-threshold} is continuous and strictly decreasing from $\norm{\vx-\vz}_1$ to zero as $\lambda$ ranges from zero to $\norm{\vx-\vz}_\infty$. Thus, the value of $\lambda(\vx)$ is uniquely determined.
We first verify that this operator family can be used to define instances in $\cB_{\p,\epsilon}.$

\begin{lemma}\label{lemma:ell_p-T-in-class}
    Fix any $\p\in[1,\infty)$, $\vz\in[0,1]^{\d}$, and $\hstep>0.$ Then, $\mT^\vz$ defined by \eqref{eq:ell_infty-op-family} with clipping function \eqref{eq:water-filling-threshold} is nonexpansive with respect to the $\ellp$ norm.
\end{lemma}

\begin{proof}
By \eqref{eq:water-filling-threshold}, each nonempty $I\subseteq[\d]$ satisfies $\sum_{i\in I}|x_i-\z_i|-|I|\lambdaz(\vx)\leq\hstep$. If $\lambdaz(\vx)>0$, equality holds for $I=\newtarget{not:water-filling-active-set}{\cCwater}:=\{i:|x_i-\z_i|>\lambdaz(\vx)\}$.
Hence $\lambdaz(\vx)=\max\big\{0,\max_{\emptyset\ne I\subseteq[\d]}\tfrac{\sum_{i\in I}|x_i-\z_i|-\hstep}{|I|}\big\}$, which is $\tfrac{\sum_{i\in\cCwater}|x_i-\z_i|-\hstep}{|\cCwater|}$ when positive.

This implies that $\lambdaz(\cdot)$ is continuous and piecewise affine, since it is a finite maximum of affine functions. For such a function, we can prove nonexpansivity by bounding the operator norm of the Jacobian in each affine piece. Let then $\newtarget{not:jacobian}{\J}(\vx)$ denote the Jacobian of $\mT^\vz$ for \(\vx\) in the interior of one of its affine regions. If $\lambdaz(\vx)=0$ on this region, then $\mT^\vz(\vx)=\vz$ and $\J(\vx)=\vzero$. Otherwise, let $\sigma_i:=\sign(x_i-\z_{i})$ for $i\in \cCwater$. We take the region small enough so that $\cCwater$ and these signs are fixed. Thus, by the above, for any $\vu\in\sR^{\d}$,
$[\J(\vx)\vu]_i=u_i$ for $i\notin\cCwater$ and $[\J(\vx)\vu]_i=\frac{\sigma_i}{|\cCwater|}\sum_{j\in\cCwater}\sigma_j u_j$ for $i\in\cCwater$.
Jensen's inequality gives $\abs{\frac{1}{|\cCwater|}\sum_{j\in\cCwater}\sigma_j u_j}^{\p}\leq\frac{1}{|\cCwater|}\sum_{j\in\cCwater}|u_j|^{\p}$. Summing the $\p$\textsuperscript{th} powers of the Jacobian coordinates thus gives $\norm{\J(\vx)\vu}_{\p}^{\p}\leq\sum_{i\notin\cCwater}|u_i|^{\p}+\sum_{j\in\cCwater}|u_j|^{\p}=\norm{\vu}_{\p}^{\p}$.
Thus, $\mTz$ is $\ellp$-nonexpansive.
\end{proof}

The next residual formula identifies when a query is revealing for $s=1$.

\begin{lemma}\label{lemma:ell_p-op-properties}
    Fix any $\vz\in[0,1]^{\d}$ and $\hstep>0.$ Then $\vz$ is the unique fixed point of $\mT^\vz$. For every $\vx\in[0,1]^{\d}$, $\norm{\mT^\vz(\vx)-\vx}_1=\min\{\hstep,\norm{\vx-\vz}_1\}$.
\end{lemma}

\begin{proof}
By \eqref{eq:1_norm_residual}, the residual equals $\sum_{i=1}^{\d}(|x_i-\z_i|-\lambdaz(\vx))_+$. If $\norm{\vx-\vz}_1\leq\hstep$, then $\lambdaz(\vx)=0$ and this sum is $\norm{\vx-\vz}_1$. Otherwise \eqref{eq:water-filling-threshold} implies the sum is $\hstep$. The residual therefore equals $\min\{\hstep,\norm{\vx-\vz}_1\}$ and is zero only at $\vx = \vz$.
\end{proof}

\begin{theorem}[Lower bound for $\ellp$-nonexpansive maps on the unit cube]
\label{thm:ell-p-lower-bound}
    Let $1\leq \p<\infty$, $\epsilon\in(0,1/(12\d^{1-1/\p})]$, and $n=\lfloor1/(6\epsilon \d^{1-1/\p})\rfloor+1$. Any randomized algorithm that solves all instances in $\cB_{\p,\epsilon}$ using at most $\Nqueries$ queries per instance must satisfy
$\Nqueries\geq\frac{\d\log(n)-\log(3/2)}{\log(4\d)}-\d$.
For fixed $a>0$ and $\epsilon=O(\d^{-(2-1/\p+a)})$, this gives $\Nqueries=\Omega(\d\log(1/\epsilon)/\log\d)$. %
\end{theorem}

\begin{proof}
Let $\hstep=2\epsilon \d^{1-1/\p}$ and $\Delta=3\hstep=6\epsilon \d^{1-1/\p}$.
We consider the family of instances given by \eqref{eq:ell_infty-op-family} with clipping function \eqref{eq:water-filling-threshold} and grid parameters $\vz\in \G^{\d}$ as in \Cref{lem:counting-lemma}.
\Cref{lemma:ell_p-T-in-class,lemma:ell_p-op-properties} establish nonexpansivity and uniqueness of the fixed point. We check the hypotheses of \Cref{lem:counting-lemma} for $s=1$.
\textup{(i)}~This follows directly from \Cref{lemma:ell_p-op-properties}.
\textup{(ii)}~Let $\vx\in[0,1]^{\d}$ be a revealing query and $\vy$ be the corresponding answer. By \Cref{lemma:ell_p-op-properties}, $\norm{\vx-\vz}_1=\norm{\vy-\vx}_1<\hstep$, so $\lambdaz(\vx)=0$ and $\vy=\vz$. Hence, $\vz$ is uniquely determined by the query-answer pair.
\textup{(iii)}~For $i\in[\d]$, let $S_i(\vx)=\G\cap(x_i-\hstep,x_i+\hstep)$.
Each parameter giving a revealing answer belongs to $\prod_{i=1}^{\d} S_i(\vx)$, since $\norm{\vx-\vz}_1<\hstep$. Each $S_i(\vx)$ has at most one element, since $\Delta>2\hstep$.

If an output $\vxh$ has $\ellp$ residual at most $\epsilon$, its $\ell_1$ residual is at most $\d^{1-1/\p}\epsilon=\hstep/2<\hstep$ by H\"older's inequality.
By \Cref{lemma:ell_p-op-properties} and \eqref{eq:water-filling-threshold}, this implies $\lambdaz(\vxh)=0$, so $\mTz(\vxh)=\vz$ and $\norm{\vxh-\vz}_{\p}\leq\epsilon$. Grid separation $\Delta>2\epsilon$ permits at most one successful instance per output.
Now fix the internal randomness of the algorithm. By \Cref{lem:counting-lemma}, the number of different outputs of the algorithm is bounded by $(4\d)^{\d+\Nqueries}$. On the other hand, the number of instances is $|\G|^{\d}=n^{\d}$, so its success probability over a uniformly chosen instance is at most $(4\d)^{\d+\Nqueries}/n^{\d}$.
The same bound holds after averaging over the algorithm's randomness. Success on every instance with probability at least $2/3$ then implies $(4\d)^{\d+\Nqueries}\geq\tfrac23 n^{\d}$, which gives the stated query bound.
The asymptotic claim follows from $n\geq1/(6\epsilon \d^{1-1/\p})$, since $\log(1/\epsilon)-\log(24\d^{2-1/\p})=\Omega(\log(1/\epsilon))$ in the specified regime.
\end{proof}

\begin{remark}[Lower bounds on the unit $\ellp$ ball]
For $1\leq \p<\infty$, the cube lower bound transfers to the unit ball $\newtarget{not:unit-ball}{\Ball}=\{\vx\in\mathbb R^{\d}:\norm{\vx}_{\p}\leq 1\}$. Let $r=\d^{-1/\p}$ and $\newtarget{not:inner-cube}{\Q}=[-r,r]^{\d}\subseteq \Ball$. The map $\newtarget{not:cube-scaling}{\Smap}(\vu)=r(2\vu-\mathbf{1})$ maps $[0,1]^{\d}$ to $\Q$. Let $\newtarget{not:cube-projection}{\PQ}$ clip each coordinate to $[-r,r]$. Scalar clipping is $1$-Lipschitz, so $\PQ$ is nonexpansive in $\ellp$.

For a cube instance $\mT$, define $\newtarget{not:ball-map}{\mF}(\vx)=\Smap\bigl(\mT(\Smap^{-1}(\PQ\vx))\bigr)$ for $\vx\in\Ball$.
The scaling factors of $\Smap$ and $\Smap^{-1}$ cancel, so $\mF$ is nonexpansive and has image in $\Q$. Since $\mF(\vx)=\mF(\PQ\vx)$, querying outside $\Q$ gives the same answer as querying its projection. Each ball query is simulated by one cube query at $\Smap^{-1}(\PQ\vx)$.
    Moreover, for $\vu=\Smap^{-1}(\PQ\vx)$, we have $\norm{\mT(\vu)-\vu}_{\p}=\norm{\mF(\vx)-\PQ\vx}_{\p}/(2r)\leq\norm{\mF(\vx)-\vx}_{\p}/(2r)$ by nonexpansivity of $\PQ$ and $\mF(\vx)\in\Q$. Thus an $\epsilon$-residual point on $B_p^d$ yields an $\epsilon/(2r)$-residual point on $[0, 1]^d$, with the same queries and success probability.

Substituting $\epsilon/(2r)$ in \Cref{thm:ell-p-lower-bound} gives $N\geq\frac{\d\log n-\log(3/2)}{\log(4\d)}-\d$ with $n=\lfloor 1/(3\d\epsilon)\rfloor+1$ for $0<\epsilon\leq 1/(6\d)$.
The cube theorem uses $\log(2r/\epsilon)=\log(1/\epsilon)-(\log \d)/\p+\log 2$. For any fixed $a>0$, the ball bound has the same order $\Omega(\d\log(1/\epsilon)/\log \d)$  when $\epsilon=O(\d^{-(2+a)})$.
\end{remark}

\section{Conclusion}

We proved oracle lower bounds for approximating fixed-point residuals of $\ellp$-nonexpansive self-maps of the unit cube and $\ell_p$-ball. For $\d\ll\mathrm{poly}(1/\epsilon)$, the bounds are within a factor $O(\log\d)$ of the upper bounds for $\elltwo$ \citep{huang1999approximating} and $\ellinf$ \citep{chen2025computing}. Our constructions leave this gap even for deterministic algorithms. For finite $\p\ne 2$, the best upper bound is $O(\d^2\log(1/\epsilon))$ \citep{haslebacher2026query}. We conjecture that most of this larger gap can be closed by improving the upper bound.
\section*{Acknowledgements}

Jelena Diakonikolas was supported in part by the Air Force Office of Scientific Research under award number FA9550-24-1-0076, NSF CAREER Award CCF-2440563, and NSF MFAI Award DMS-2502282. Any opinions, findings, conclusions, or recommendations expressed in this material are those of the authors and do not necessarily reflect the views of the U.S.\ Department of Defense. Crist\'obal Guzm\'an was partially funded by ANID FONDECYT 1251029 grant, ANID Basal FB210017 National Center
for Artificial Intelligence CENIA, and the Data Science Institute of the University of Wisconsin-Madison.
David Martínez-Rubio thanks OpenAI for free access to their models, and was partially funded by grant PID2024-160448NA-I00, La Caixa Junior Leader Fellowship 2025 with code LCF/BQ/PI25/12100033, and a 2025 Leonardo Grant for Scientific Research and Cultural Creation from the BBVA Foundation. Part of this work was done while Crist\'obal Guzm\'an and David Martínez-Rubio were visiting Jelena Diakonikolas at UW-Madison. We thank %
the Data Science Institute at UW-Madison for supporting Guzm\'an's visit.

\textbf{AI Methodology.} The initial lower bounds in this paper were obtained with AI assistance, using OpenAI GPT Sol and Astra models, through a long sequence of prompts in which the authors supplied ideas and basic elements of the constructions, including the clipping idea to hide information for many coordinates in parallel. These core ideas and elements were obtained during in-person meetings, while CG and DMR were visiting JD in June 2026. The authors then refined the proofs and wrote them from scratch, using AI as an additional verification tool. AI assisted with literature search and editing, most of which the authors did themselves. The authors take full responsibility for the paper.

\printbibliography
\end{document}